\documentclass{article}

\usepackage{arxiv}

\usepackage[utf8]{inputenc} 
\usepackage[T1]{fontenc}    
\usepackage{amsmath}
\usepackage{amsthm}
\usepackage{tikz}
\usetikzlibrary{arrows.meta,calc}
\usepackage{lineno}
\usepackage{hyperref}       
\usepackage{url}            
\usepackage{booktabs}       
\usepackage{amsfonts}       
\usepackage{nicefrac}       
\usepackage{microtype}      
\usepackage{cleveref}       
\usepackage{graphicx}
\usepackage[numbers]{natbib}
\usepackage{doi}
\usepackage{placeins}

\definecolor{geomcurve}{RGB}{0,158,115}
\definecolor{geomtangent}{RGB}{0,114,178}
\newtheorem{proposition}{Proposition}

\hypersetup{%
    pdftitle={Nearfield Evaluation of BEM Potentials},
    pdfauthor={Rafael Dorigo, Joachim Sch\"oberl, Lucy Weggler},
    pdfkeywords={netgen ngsolve, ngsbem, high order boundary element methods, nearfield evaluation, singularity extraction, singular integrals, semianalytical integration}
    }

\title{Nearfield Evaluation of BEM Potentials}

\author{
        Rafael Dorigo\footnotemark[3]
        \and Joachim Sch\"oberl\footnotemark[3]
        \and Lucy Weggler\footnotemark[2]
        }

\renewcommand{\shorttitle}{Nearfield Evaluation of BEM Potentials}

\begin{document}

\maketitle
\renewcommand{\thefootnote}{\fnsymbol{footnote}}

\footnotetext[2]{ Hochschule f\"ur Technik und Wirtschaft Berlin, {\tt lucy.weggler@htw-berlin.de}.}
\footnotetext[3]{ Technische Universit\"at Wien, {\tt joachim.schoeberl@tuwien.ac.at}, {\tt rafael.dorigo@tuwien.ac.at}.}

\begin{abstract}

Boundary element potentials become difficult to evaluate when targets approach the surface, as the kernel becomes nearly singular and standard quadrature rules lose accuracy. We present a simple nearfield evaluation scheme for single and double layer potentials of Laplace and Helmholtz operators on curved high-order boundary elements in three dimensions.

The method combines an analytic treatment of the leading singular contribution with standard Duffy quadrature for the remainder. This reduces the singularity of the integrands by one order, with bounds independent of the target distance. At the same time, the method is straightforward to implement: existing Gaussian and Duffy quadrature routines can be retained, with only a small set of analytic formulas required for the additional contribution.

Numerical experiments in a BEM postprocessing setting show accurate evaluation for targets very close to the surface, where standard Gaussian and plain Duffy quadrature fail. A separate double layer jump experiment isolates the more singular potential and confirms the predicted nearfield behaviour. The method remains effective also for increasing wavenumbers, with small representation errors up to $\kappa=50$.
\end{abstract}

\keywords{netgen ngsolve, ngsbem, high order boundary element methods, nearfield evaluation, singularity extraction, singular integrals, semianalytical integration}

\section{Introduction}\label{sec:intro}

Layer potentials must often be evaluated at targets close to the boundary, for example when the solution of a boundary integral equation is postprocessed near the surface or in collocation type discretizations. We study this nearfield evaluation for prescribed densities on curved high order boundary elements, independently of how the densities were obtained.

Let \(\Gamma\) be a piecewise smooth closed surface in three dimensions with outward unit normal \(\boldsymbol n\), and let \(\boldsymbol x\notin\Gamma\) be the target. For a wave number \(\kappa\ge0\), the Helmholtz single and double layer potentials with density \(\varphi\) are
\begin{equation}\label{eq:layer_potentials}
S(\varphi)(\boldsymbol x)=\int_\Gamma k_\kappa(\boldsymbol x,\boldsymbol y)\,\varphi(\boldsymbol y)\,\mathrm d\sigma_y,
\qquad
D(\varphi)(\boldsymbol x)=\int_\Gamma \partial_{n_y}k_\kappa(\boldsymbol x,\boldsymbol y)\,\varphi(\boldsymbol y)\,\mathrm d\sigma_y,
\end{equation}
with
\begin{equation}\label{eq:helmholtz_kernel}
k_\kappa(\boldsymbol x,\boldsymbol y)=\dfrac{e^{i\kappa\|\boldsymbol x-\boldsymbol y\|}}{4\pi\|\boldsymbol x-\boldsymbol y\|},
\end{equation}
see Steinbach~\cite{steinbach2008numerical}. For \(\kappa=0\) the kernel functions are the Laplace kernels
\begin{equation}\label{eq:laplace_kernels}
k_0(\boldsymbol x,\boldsymbol y)=\frac{1}{4\pi\|\boldsymbol x-\boldsymbol y\|},
\qquad
\partial_{n_y}k_0(\boldsymbol x,\boldsymbol y)=\frac{(\boldsymbol x-\boldsymbol y)\cdot\boldsymbol n_y}{4\pi\|\boldsymbol x-\boldsymbol y\|^3}.
\end{equation}
The element maps and densities are fixed data, and the integrals are evaluated element by element. For a target at distance \(\delta\) from \(\Gamma\), the kernel functions have peaks of order \(1/\delta\) and \(1/\delta^2\), respectively, with width of order \(\delta\) near the closest point. Consequently, a fixed Gaussian rule cannot resolve the integrands as \(\delta\to0\).

The proposed method adds and subtracts an analytically integrable Laplace reference contribution defined on the planar tangent element with constant density. This gives an exact decomposition in which the curved geometry and variable density remain in the numerical correction. For Helmholtz potentials, the Laplace contribution is extracted in the same way and the remaining Helmholtz correction is integrated numerically.

Related approaches include transformations adapted to the singularity~\cite{duffy1982quadrature,sauter2011boundary}, singularity subtraction~\cite{montanelli2022curved,montanelli2024strongly}, and local expansions~\cite{wala2019qbx}. Sauter and Schwab develop quadrature strategies for the singular and nearly singular double integrals occurring in Galerkin BEM matrix entries~\cite{sauter2011boundary}. These formulas address a different setting from the present problem, where the target point is fixed and only the source element is integrated. For semianalytical integration of flat, low order boundary triangular elements, Rjasanow and Steinbach give explicit integral formulas for the Laplace kernels~\cite{rjasanow2007fast}. Quadrature by Expansion provides another approach to singular and near-singular evaluation; Wala and Kl\"ockner combine it with a modified fast multipole method in three dimensions~\cite{wala2019qbx}.

For curved Helmholtz boundary elements, Montanelli, Aussal, and Haddar combine singularity subtraction, continuation, and transplanted Gaussian quadrature for weakly singular and near-singular integrals and demonstrate the approach in numerical experiments including three dimensional scattering~\cite{montanelli2022curved}. The strongly singular case, including the double layer setting, is treated by Montanelli, Collino, and Haddar~\cite{montanelli2024strongly}. These works are closest to ours. In contrast, our subtraction uses only a constant density Laplace reference term on the planar tangent element.

The planar reference contribution can be evaluated analytically using the single and double layer formulas of Gumerov and Duraiswami, which express the corresponding integrals as sums of edge primitives~\cite{gumerov2021analytical}. Kaneko, Gumerov, and Duraiswami extend this analytical construction to polynomial densities on flat elements, including single layer, double layer, adjoint double layer, and hypersingular potentials~\cite{kaneko2023analytical}. 

The contribution of this paper is threefold. First, we formulate an exact tangent plane subtraction for curved high order elements that requires only planar Laplace polygon formulas with constant density as analytic input, while retaining the complete curved geometry and prescribed nonconstant density in the remainder. Second, we describe the implementation of the remainder using a Duffy rule centered at the computed closest point and distinguish its geometric, density, and Helmholtz components. Third, we prove that the integrands of the remainder are at least one order less singular than the original integrands for both kernels, with constants independent of the target distance. We assess the procedure on fixed high order curved data through two complementary Helmholtz experiments: a complete representation formula test and a direct double layer jump test. An additional wavenumber study examines the representation error under joint geometry and density order refinement.

The analysis covers targets off the surface, with the closest point anywhere on the element, including edges and vertices. 

Section~\ref{sec:singularity_extraction} presents the extraction method and its quadrature realization. Section~\ref{sec:high_order_bem} studies the local remainders, and Section~\ref{sec:numerical_experiments} reports the numerical experiments. Finally, Section~\ref{sec:conclusions} summarizes the main findings and discusses their application to Maxwell potentials.   

\section{Nearfield Evaluation by Singularity Extraction}\label{sec:singularity_extraction}

In this section, we first introduce the setting and the exact decomposition underlying our approach, and then describe the nearfield quadrature used for its numerical evaluation.

\subsection{Setting}

Let \(\mathcal T=\mathcal P(\hat T)\) be one curved element of the mesh, with element map \(\mathcal P\) on a closed convex planar reference element \(\hat T\) with polygonal boundary, let \(\boldsymbol x\notin\mathcal T\) be the target, and let \(\boldsymbol x_0\) be the closest point of \(\mathcal T\) to \(\boldsymbol x\). The tangent element is \(T=P(\hat T)\), where
\[
P(\hat{\boldsymbol y})=\boldsymbol x_0+D\mathcal P(\hat{\boldsymbol x}_0)(\hat{\boldsymbol y}-\hat{\boldsymbol x}_0), \qquad \boldsymbol x_0 = \mathcal P(\hat{\boldsymbol x}_0),
\]
is the first order Taylor map of \(\mathcal P\) at \(\hat{\boldsymbol x}_0\). The affine image \(T\) is a planar polygon, with constant unit normal \(\boldsymbol n_0\) and constant derivative \(DP\). With the Helmholtz kernel \eqref{eq:helmholtz_kernel}, we write \(G_\kappa\) for either \(k_\kappa\) (single layer) or \(\partial_{n_y}k_\kappa\) (double layer). Further, \(\varphi_0=\varphi(\boldsymbol x_0)\) denotes the value of the density \(\varphi\) defined on \(\mathcal T\) at \(\boldsymbol x_0\).

\subsection{Exact decomposition}\label{subsec:kernel_decomposition}

For both kernels, adding and subtracting the planar reference gives the identity
\begin{equation}\label{eq:exact_decomposition}
\begin{aligned}
\int_{\mathcal T}G_\kappa\varphi\,\mathrm d\sigma
={}&\underbrace{ \varphi_0 \int_TG_0\,\mathrm d\sigma }_{ \displaystyle{ \text{planar reference}}} + \underbrace{ \int_{\mathcal T}(G_\kappa-G_0)\varphi\,\mathrm d\sigma}_{\displaystyle{ \text{Helmholtz correction}}} \\[2ex]
& + \underbrace{\varphi_0\left(\int_{\mathcal T}G_0\,\mathrm d\sigma-\int_TG_0\,\mathrm d\sigma\right) +\int_{\mathcal T}G_0(\varphi-\varphi_0)\,\mathrm d\sigma }_{\displaystyle{\text{geometry and density correction}}},
\end{aligned}
\end{equation}
where, on \(T\), the source normal in \(\partial_{n_y}k_0\) is the constant \(\boldsymbol n_0\). The four terms on the right are the planar reference, the Helmholtz correction, the geometric correction, and the density correction. The planar reference is the only analytic term; for both kernels it is evaluated in closed form with the polygon single and double layer formulas of Gumerov and Duraiswami~\cite{gumerov2021analytical}. The other three terms are integrated numerically.

The single layer Helmholtz correction has the expansion
\[
k_\kappa-k_0=\frac{e^{i\kappa r}-1}{4\pi r}
=\frac{i\kappa}{4\pi}-\frac{\kappa^2}{8\pi}r+\mathcal O(r^2), \qquad r=\|\boldsymbol x-\boldsymbol y\|,
\]
so it is continuous and Lipschitz in the spatial variables, but it is generally not differentiable at the diagonal \(r=0\). The double layer correction \(\partial_{n_y}(k_\kappa-k_0)\) is bounded, with a direction dependent limit at the diagonal.

The geometric and density corrections are discussed and estimated in detail in Section~\ref{sec:high_order_bem}.

\subsection{Nearfield quadrature}

An element \(\mathcal T=\mathcal P(\hat T)\) is a \emph{nearfield element} of the
target \(\boldsymbol x\) if \(\boldsymbol x\) lies within about one element size of it, i.e.,

\[ \mathcal T \, \text{is a nearfield element}: \; \Leftrightarrow \; \|\boldsymbol x-\mathcal P(\hat{\boldsymbol c})\|<\|D\mathcal P(\hat{\boldsymbol c})\|_F,
\]
with \(\hat{\boldsymbol c}\) the centroid of \(\hat T\). An element that is not a nearfield element is a \emph{far field element}.

On a far field element the target stays at a distance at least comparable to the element size, so the integrand is smooth on the element and
\[
\int_{\mathcal T}G_\kappa\varphi\,\mathrm d\sigma
\]
is integrated numerically with the Gauss rule of the requested order, without decomposition.

\begin{figure}[tbp]
\centering
\input{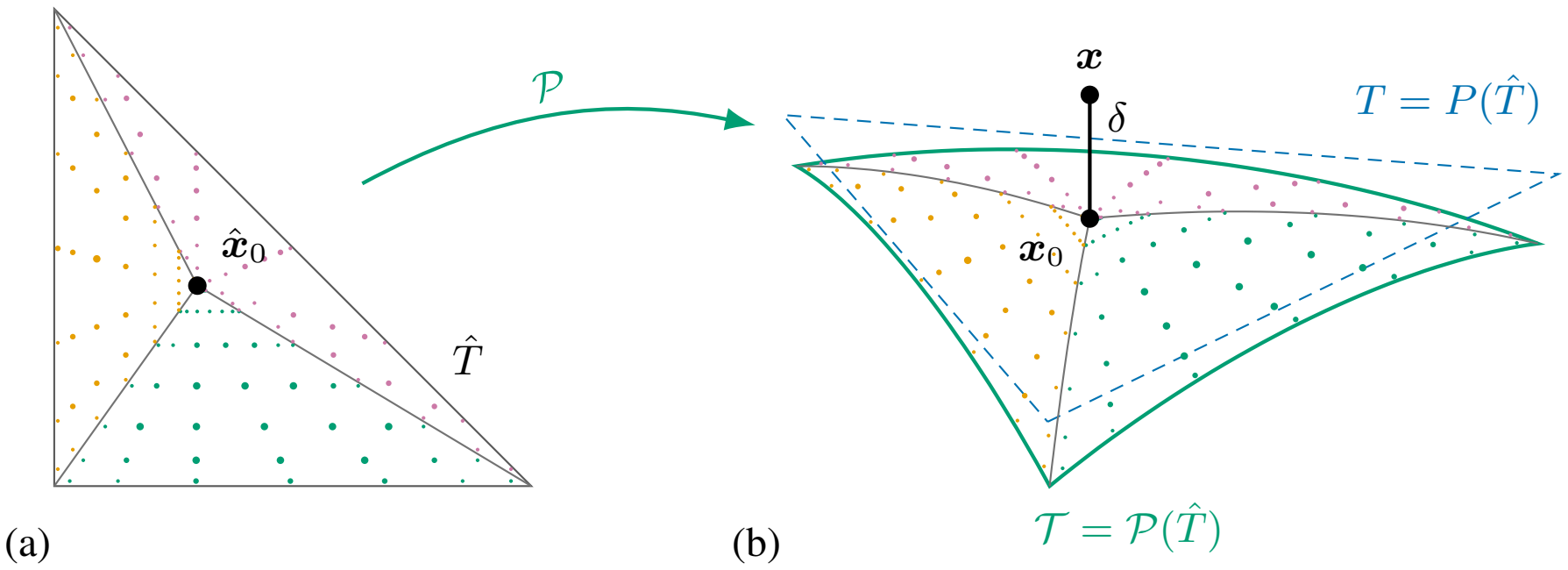}
\caption{Construction of the Duffy rule \(Q\) for a target \(\boldsymbol x\) at distance \(\delta\) from a curved element. (a) The reference element \(\hat T\) is split at the reference point \(\hat{\boldsymbol x}_0\) into three subtriangles, each carrying a tensor Gauss rule mapped by the Duffy transformation, so that the points cluster at \(\hat{\boldsymbol x}_0\) (dot color marks the subtriangle, dot size the weight). (b) The element map \(\mathcal P\) carries these points and the subtriangle edges onto the curved element \(\mathcal T=\mathcal P(\hat T)\), with \(\hat{\boldsymbol x}_0\) going to the closest point \(\boldsymbol x_0\); the dashed triangle is the tangent element \(T=P(\hat T)\), onto which \(P\) maps the same points for the subtracted planar term of step~3.}
\label{fig:duffy_rule}
\end{figure}

On a nearfield element, the contribution is computed in three steps.
\begin{enumerate}
\item The reference point \(\hat{\boldsymbol x}_0\) is obtained by a constrained Gauss--Newton iteration. With \(\hat{\boldsymbol x}_0\) we compute the closest point \(\boldsymbol x_0=\mathcal P(\hat{\boldsymbol x}_0)\), the density value \(\varphi_0\) and the tangent element \(T=P(\hat T)\).
\item A Duffy rule \(Q\) centered at \(\hat{\boldsymbol x}_0\) is built on
  \(\hat T\): the reference element is split into triangles with common vertex
  \(\hat{\boldsymbol x}_0\), and a tensor Gauss rule of the requested order is
  mapped to each subtriangle by the Duffy transformation~\cite{duffy1982quadrature} (see Figure~\ref{fig:duffy_rule}).
\item The curved integrand and the planar integrand are integrated with the same
  rule \(Q\), and the planar reference is replaced by its closed form value from
  the polygon formulas of Gumerov and Duraiswami~\cite{gumerov2021analytical}:

\[ \underbrace{ \vphantom{\displaystyle Q\bigl[G_\kappa(\boldsymbol x,\mathcal P)\,\varphi(\mathcal P)\,\mathcal J\bigr] - \varphi_0 Q\bigl[G_0(\boldsymbol x,P)\,J\bigr] } \varphi_0\int_T G_0\,\mathrm d\sigma }_{\displaystyle\text{analytic}} + \underbrace{ \vphantom{\displaystyle \varphi_0\int_T G_0\,\mathrm d\sigma } Q\bigl[G_\kappa(\boldsymbol x,\mathcal P)\,\varphi(\mathcal P)\,\mathcal J\bigr] - \varphi_0 Q\bigl[G_0(\boldsymbol x,P)\,J\bigr] }_{\displaystyle\text{Duffy}}, \]
with Jacobian \(\mathcal J\) according to \(\mathcal P\) and \(J\) according to \(P\), respectively.
\end{enumerate}
Since \(Q\) is linear, step~3 equals the planar reference plus \(Q\) applied to the three corrections in \eqref{eq:exact_decomposition}.

The Jacobian of the Duffy transformation vanishes linearly at \(\hat{\boldsymbol x}_0\)~\cite{duffy1982quadrature,sauter2011boundary}, so remainders that grow like the inverse distance to the closest point, such as the double layer remainders of Section~\ref{sec:high_order_bem}, become bounded after the transformation.

\section{Local Remainder Estimates}\label{sec:high_order_bem}

We estimate the geometric and density corrections in \eqref{eq:exact_decomposition}. The geometric ingredients are a quadratic displacement from the tangent element and linear variations of surface measure, normal, and density. Together they reduce the singularity by one order. Throughout this section, \(C\) denotes a positive constant that may change between inequalities. It may depend on the fixed element map and the prescribed densities, but not on the target distance \(\delta\).

\subsection{Geometric approximation}\label{subsec:geometric_approximation}

Assume that \(\mathcal P\in C^2(\hat T)\) is regular and injective on the closed convex reference element \(\hat T\). Let \(\boldsymbol x_0=\mathcal P(\hat{\boldsymbol x}_0)\) be a closest point to the target \(\boldsymbol x\notin\mathcal T\), and let \(P\) be the tangent map of Section~\ref{sec:singularity_extraction}. Its derivative \(DP=D\mathcal P(\hat{\boldsymbol x}_0)\) and its surface Jacobian \(J\) are constant. The argument uses convexity of \(\hat T\), without restricting its number of edges, and covers both triangular and quadrilateral elements. These regularity assumptions are standard in curved element quadrature~\cite{sauter2011boundary,montanelli2022curved,montanelli2024strongly}.

\begin{figure}[tbp]
\centering
\begin{tikzpicture}[font=\small,>=Latex,
  point/.style={circle,fill=black,inner sep=1.5pt},
  map/.style={->,thick,shorten >=3pt,shorten <=3pt}]
\begin{scope}[shift={(0,2.2)}]
  \filldraw[fill=black!4,draw=black!65] (-2,-2)--(2.,-2)--(-2,2)--cycle;
  \node at (-.0,1) {$\hat T$};
  \coordinate (refzero) at (-1,-1);
  \coordinate (refy) at (-.3,-.3);
  \draw[-,thick] (refzero)--node[above left,inner sep=2pt] {$s$} (refy);
  \node[point,label=below:{$\hat{\boldsymbol x}_0$}] at (refzero) {};
  \node[point,label=below:{$\hat{\boldsymbol y}$}] at (refy) {};
  \node[align=center] at (0,-2.25) {Reference triangle};
\end{scope}
\begin{scope}[shift={(6,4)},x={(1.35cm,.13cm)},y={(.50cm,.76cm)},z={(0cm,1cm)}]
  \path[fill=geomcurve!10,draw=geomcurve,thick]
    plot[domain=0:1,samples=30,variable=\t]
      ({-1+2.35*\t+.25*((-1+2.35*\t)^2+.49)},-.7, {-.22*((-1+2.35*\t)^2+.49)})
    --plot[domain=0:1,samples=30,variable=\t]
      ({1.35-1.70*\t+.25*((1.35-1.70*\t)^2+(-.7+2.05*\t)^2)}, {-.7+2.05*\t}, {-.22*((1.35-1.70*\t)^2+(-.7+2.05*\t)^2)})
    --plot[domain=0:1,samples=30,variable=\t]
      ({-.35-.65*\t+.25*((-.35-.65*\t)^2+(1.35-2.05*\t)^2)}, {1.35-2.05*\t}, {-.22*((-.35-.65*\t)^2+(1.35-2.05*\t)^2)}) --cycle;
  \draw[geomcurve!45] plot[domain=-.65:.65,samples=25,variable=\t]
    ({\t+.25*\t*\t},0,{-.22*\t*\t});
  \draw[geomcurve!45] plot[domain=-.7:.8,samples=25,variable=\t]
    ({.25*\t*\t},\t,{-.22*\t*\t});
  \coordinate (curvezero) at (0,0,0);
  \coordinate (curvey) at ({.35+.25*(.35*.35+.25*.25 )},.25,{-.22*(.35*.35+.25*.25)});
  \draw[geomcurve,thick] plot[domain=0:1,samples=20,variable=\t]
    ({.35*\t+.25*(.35*.35+.25*.25)*\t*\t}, {.25*\t}, {-.22*(.35*.35+.25*.25)*\t*\t});
  \node[point,label=below:{$\boldsymbol x_0$}] at (curvezero) {};
  \node[point,label=below right:{$\boldsymbol y$}] at (curvey) {};
  \node[text=geomcurve] at (.65,.8,.55) {$\mathcal T=\mathcal P(\hat T)$};
\end{scope}
\begin{scope}[shift={(6,.45)},x={(1.35cm,.13cm)},y={(.50cm,.76cm)}]
  \filldraw[fill=geomtangent!7,draw=geomtangent,thick]
    (-1,-.7)--(1.35,-.7)--(-.35,1.35)--cycle;
  \coordinate (flatzero) at (0,0);
  \coordinate (flaty) at (.35,.25);
  \draw[geomtangent,thick,-] (flatzero)--(flaty);
  \node[point,label=below:{$\boldsymbol x_0$}] at (flatzero) {};
  \node[point,label=below right:{$P(\hat{\boldsymbol y})$}] at (flaty) {};
  \node[text=geomtangent] at (.3,1.45) {$T=P(\hat T)$};
\end{scope}
\draw[map,geomcurve] (1.65,2.85) to[bend left=15]
  node[above,sloped] {$\mathcal P$} (4.4,4.15);
\draw[map,geomtangent] (1.65,1.75) to[bend right=15]
  node[below,sloped] {$P$} (4.4,.55);
\end{tikzpicture}
\caption{A reference element is illustrated here by a triangle. The same reference point \(\hat{\boldsymbol y}\) produces two source points: \(\mathcal P(\hat{\boldsymbol y})\) on the curved element and \(P(\hat{\boldsymbol y})\) on its tangent element. The two images are drawn separately for clarity; they share \(\boldsymbol x_0\) and the derivative there. The reference displacement has length \(s\). Correspondence is through the parameter \(\hat{\boldsymbol y}\), not generally through orthogonal projection.}
\label{fig:geometry_maps}
\end{figure}
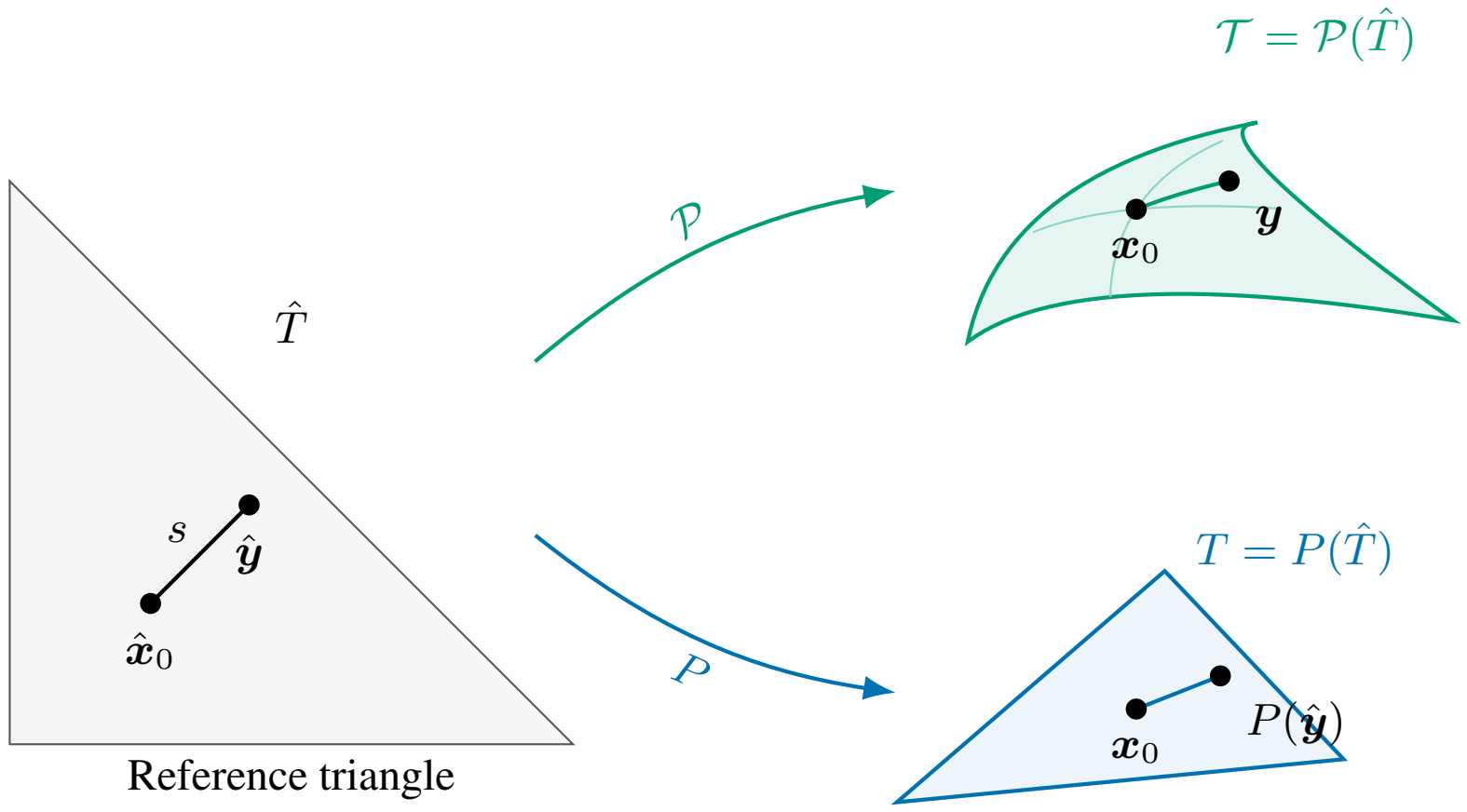

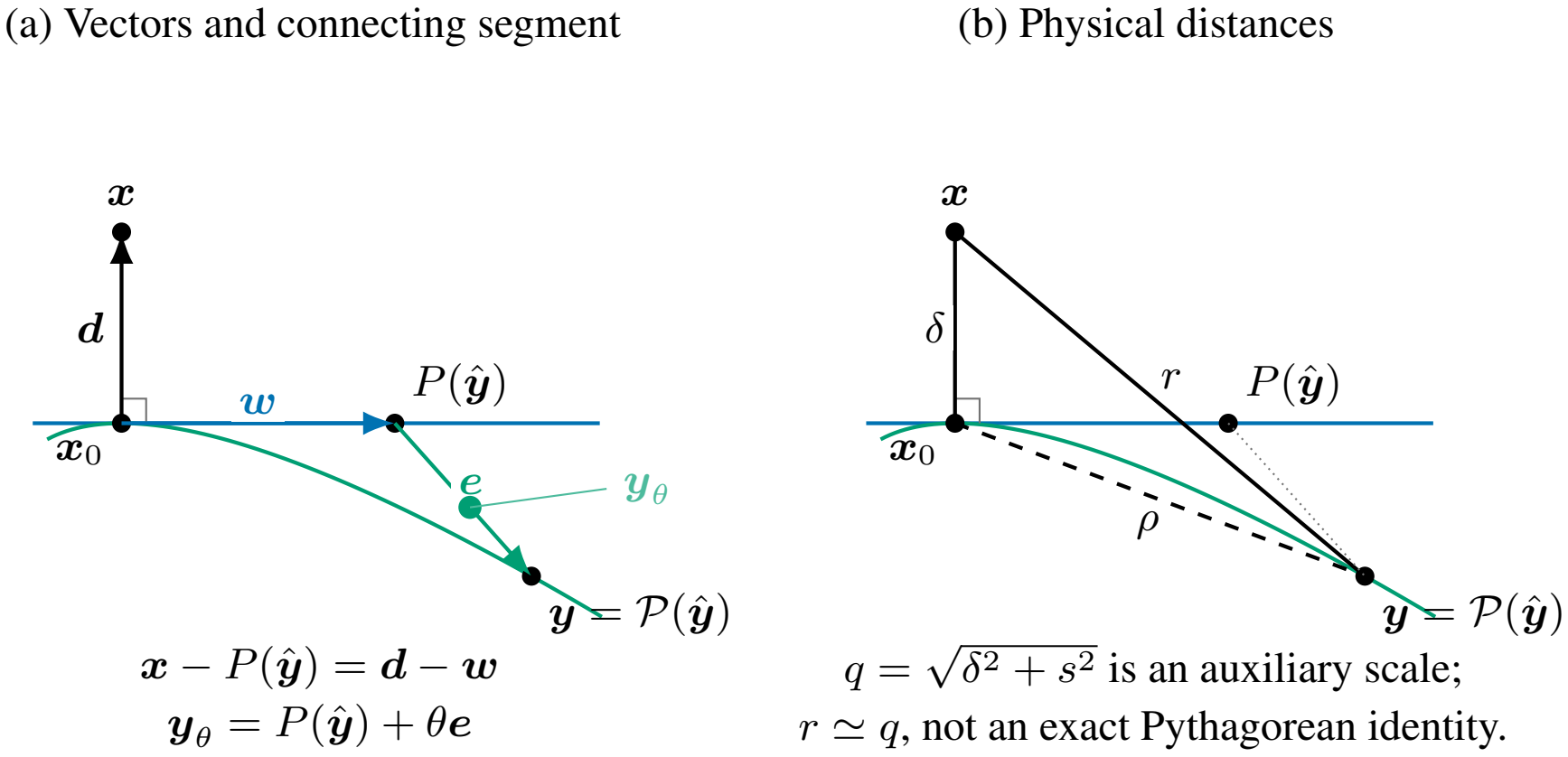
\begin{figure}[tbp]
\centering
\begin{tikzpicture}[font=\small,>=Latex,
  point/.style={circle,fill=black,inner sep=1.4pt},
  lab/.style={fill=white,inner sep=1.5pt}]
\foreach \offset/\panel in {0/a,6.1/b}{
\begin{scope}[shift={(\offset,0)}]
  \draw[geomtangent,thick] (-.65,0)--(3.5,0);
  \draw[geomcurve,thick] plot[domain=-.65:2.25,samples=60,variable=\t]
    ({\t+.25*\t*\t},{-.28*\t*\t});
  \coordinate (O\panel) at (0,0);
  \coordinate (X\panel) at (0,1.4);
  \coordinate (P\panel) at (2,0);
  \coordinate (Y\panel) at (3,-1.12);
  \node[point] at (O\panel) {};
  \node[point,label=above:{$\boldsymbol x$}] at (X\panel) {};
  \node[point] at (P\panel) {};
  \node[point] at (Y\panel) {};
  \node[below left] at (O\panel) {$\boldsymbol x_0$};
  \node[above right,font=\footnotesize] at (P\panel) {$P(\hat{\boldsymbol y})$};
  \node[below right,font=\footnotesize] at (Y\panel) {$\boldsymbol y=\mathcal P(\hat{\boldsymbol y})$};
  \draw[black!55] (0,.18)--(.18,.18)--(.18,0);
\end{scope}}
\draw[->,thick] (Oa)--node[left] {$\boldsymbol d$} (Xa);
\draw[->,thick,geomtangent] (Oa)--node[above,lab] {$\boldsymbol w$} (Pa);
\draw[->,thick,geomcurve] (Pa)--node[right,lab,pos=.4] {$\boldsymbol e$} (Ya);
\node[circle,fill=geomcurve,inner sep=1.7pt] at ($(Pa)!.55!(Ya)$) {};
\draw[geomcurve!70] ($(Pa)!.55!(Ya)$)--(3.55,-.48)
  node[right,font=\footnotesize] {$\boldsymbol y_\theta$};
\node[align=center] at (1.4,2.9) {(a) Vectors and connecting segment};
\node[align=center,font=\footnotesize] at (1.45,-2)
  {$\boldsymbol x-P(\hat{\boldsymbol y})=\boldsymbol d-\boldsymbol w$\\[2pt]
   $\boldsymbol y_\theta=P(\hat{\boldsymbol y})+\theta\boldsymbol e$};
\draw[thick] (Ob)--node[left,lab] {$\delta$} (Xb);
\draw[thick] (Xb)--node[above right,lab,pos=.48] {$r$} (Yb);
\draw[dashed,thick] (Ob)--node[below left,lab,pos=.52] {$\rho$} (Yb);
\draw[densely dotted,black!55] (Pb)--(Yb);
\node[align=center] at (7.5,2.9) {(b) Physical distances};
\node[align=center,font=\footnotesize] at (7.55,-2)
  {$q=\sqrt{\delta^2+s^2}$ is an auxiliary scale;\\[2pt]
   $r\simeq q$, not an exact Pythagorean identity.};
\end{tikzpicture}
\caption{A schematic section through an interior closest point. The brown line lies in the tangent plane and the blue curve in the curved element. (a) The vector \(\boldsymbol w=DP(\hat{\boldsymbol y}-\hat{\boldsymbol x}_0)\) ends at the tangent source; the quadratic displacement \(\boldsymbol e=\mathcal P(\hat{\boldsymbol y})-P(\hat{\boldsymbol y})\) leads to the curved source and need not be normal to the plane. The intermediate point \(\boldsymbol y_\theta\) belongs to this straight segment, not generally to the surface. (b) The physical distances are \(\delta=\|\boldsymbol d\|\), \(r=\|\boldsymbol x-\boldsymbol y\|\), and \(\rho=\|\boldsymbol y-\boldsymbol x_0\|\); \(s\) belongs to the reference element in Figure~\ref{fig:geometry_maps}. Orthogonality is shown only for the interior case; edge and vertex projections instead satisfy \(\boldsymbol d\cdot\boldsymbol w\le0\).}
\label{fig:geometry_distances}
\end{figure}

Figure~\ref{fig:geometry_maps} shows how the curved and tangent source points arise from the same reference point. Figure~\ref{fig:geometry_distances} distinguishes the corresponding vectors from the distances used below.

\paragraph{Distances}
For \(\boldsymbol y=\mathcal P(\hat{\boldsymbol y})\), set
\[
\begin{aligned}
\delta&=\|\boldsymbol x-\boldsymbol x_0\|,
& r&=\|\boldsymbol x-\boldsymbol y\|,\\
s&=\|\hat{\boldsymbol y}-\hat{\boldsymbol x}_0\|,
& \rho&=\|\boldsymbol y-\boldsymbol x_0\|,
\qquad q=(\delta^2+s^2)^{1/2}.
\end{aligned}
\]
Here \(s\) is a reference distance, \(\rho\) and \(r\) are physical distances, and \(q\) combines the parameter displacement with the target distance. Regularity and injectivity on the compact reference element give \(c_1s\le\rho\le c_2s\). Minimality and the triangle inequality yield
\[
\delta\le r,\qquad c_1s\le\rho\le r+\delta\le2r,
\qquad r\le\delta+c_2s.
\]
Consequently,
\begin{equation}\label{eq:curved_distance_comparison}
q^2\le(1+4/c_1^2)r^2,
\qquad r\le(1+c_2)q,
\qquad\text{hence}\quad r\simeq q.
\end{equation}
The comparison constants are independent of \(\delta\). In particular, it holds \(1/r\le C/q\) and \(1/r^2\le C/q^2\) equally to interior, edge, and vertex closest points.

\paragraph{Tangent geometry}
The surface Jacobians are
\[
\mathcal J(\hat{\boldsymbol y})
=\|\partial_1\mathcal P(\hat{\boldsymbol y})\times\partial_2\mathcal P(\hat{\boldsymbol y})\|,
\qquad J=\|\partial_1P\times\partial_2P\|=\mathcal J(\hat{\boldsymbol x}_0).
\]
Pullback to \(\hat T\) multiplies any integrand defined on the curved element \(\mathcal T\) by \(\mathcal J\) and any integrand defined on the tangent element by \(J\). To assess the gain of the linearization we explicitly introduce the difference \(\boldsymbol e=\mathcal P-P\). Due to regularity Taylor's theorem gives
\begin{equation}\label{eq:taylor_estimate}
\|\boldsymbol e\|\le Ms^2 \quad \text{ with } M=\frac12\max_{\hat T}\|D^2\mathcal P\|.
\end{equation}
As the cross product defining \(\mathcal J\) is \(C^1\) and bounded away from zero, its norm and normalization are \(C^1\). Therefore it holds
\begin{equation}\label{eq:regularity_estimate}
|\mathcal J-J|\le Cs,\qquad
\|\boldsymbol n-\boldsymbol n_0\|\le Cs,
\end{equation}

To control the tangent distance, set
\[
\boldsymbol d=\boldsymbol x-\boldsymbol x_0,
\qquad \boldsymbol w=DP(\hat{\boldsymbol y}-\hat{\boldsymbol x}_0).
\]
At an interior closest point, \(\boldsymbol d\cdot\boldsymbol w=0\) by stationarity. At an edge or vertex, the segment toward \(\hat{\boldsymbol y}\) remains within \(\hat T\) by convexity, and one-sided optimality gives
\[
0\le\left.\frac{\mathrm d}{\mathrm dt}
\|\boldsymbol x-\mathcal P(\hat{\boldsymbol x}_0+t(\hat{\boldsymbol y}-\hat{\boldsymbol x}_0))\|^2
\right|_{t=0^+}
=-2\boldsymbol d\cdot\boldsymbol w.
\]
Thus \(\boldsymbol d\cdot\boldsymbol w\le0\) in all cases, reflecting the fact that the distance is minimized at \(\boldsymbol x_0\) along every admissible direction.
 If \(\sigma_0\) is the smallest singular value of \(DP\), then
\begin{equation}\label{eq:tangent_distance}
\|\boldsymbol x-P(\hat{\boldsymbol y})\|^2
=\|\boldsymbol d-\boldsymbol w\|^2
\ge\delta^2+\sigma_0^2s^2\ge c_0^2q^2,
\qquad c_0=\min(1,\sigma_0).
\end{equation}

\paragraph{Geometric remainders}
The following bounds concern the pulled-back integrands of the geometric correction. Their integrals over \(\hat T\), multiplied by the density at \(\boldsymbol x_0\), give the corresponding terms in \eqref{eq:exact_decomposition}. In the double layer formulas, \(\partial_{n_0}k_0=\boldsymbol n_0\cdot\nabla_y k_0\) denotes differentiation in the fixed tangent normal direction, including at points off the tangent plane.

\begin{proposition}\label{prop:geometric_remainders}
Under the preceding assumptions, the geometric remainder integrands satisfy
\begin{equation}\label{eq:geometric_bound_single}
|k_0(\boldsymbol x,\mathcal P)\mathcal J-k_0(\boldsymbol x,P)J|
\le C\left(\frac{s}{q}+\frac{s^2}{q^2}\right)\le C
\end{equation}
and
\begin{equation}\label{eq:geometric_bound_double}
|\partial_n k_0(\boldsymbol x,\mathcal P)\mathcal J
-\partial_{n_0}k_0(\boldsymbol x,P)J|
\le C\left(\frac{s}{q^2}+\frac{s^2}{q^3}\right)\le\frac{C}{q}.
\end{equation}
The constants are independent of \(\delta>0\), and the closest point may lie in the interior, on an edge, or at a vertex.
\end{proposition}

\begin{proof}
If \(M=0\), the element map is affine and both remainders vanish. Otherwise set \(s_*=c_0/(2M)\). We distinguish a neighborhood \(s\le s_*\) from its complement \(s>s_*\). For \(s\le s_*\) the quadratic Taylor error controls the entire segment between the curved source point \(\mathcal P(\hat{\boldsymbol y})\) and tangent source point \(P(\hat{\boldsymbol y})\), whereas endpoint estimates suffice if \(s>s_*\). The latter region may be empty. The constants can be chosen uniformly in the closest point, since regularity on \(\hat T\) gives a positive lower bound for \(\sigma_0\).

\emph{Case 1: \(s\le s_*\).}
For \(\boldsymbol y_\theta=P+\theta\boldsymbol e\), \(0\le\theta\le1\), equations \eqref{eq:taylor_estimate} and \eqref{eq:tangent_distance} imply
\begin{equation}\label{eq:segment_distance}
\|\boldsymbol x-\boldsymbol y_\theta\|\ge c_0q-Ms^2
\ge\tfrac{c_0}{2}q.
\end{equation}
Thus kernel derivatives can be estimated along the connecting segment.

For the single layer, split the surface measure and source displacement contributions:
\[
\begin{aligned}
k_0(\boldsymbol x,\mathcal P)\mathcal J-k_0(\boldsymbol x,P)J
={}&k_0(\boldsymbol x,\mathcal P)(\mathcal J-J)\\
&+J[k_0(\boldsymbol x,\mathcal P)-k_0(\boldsymbol x,P)].
\end{aligned}
\]
The first term is bounded by \(Cs/q\), using \eqref{eq:curved_distance_comparison} and \eqref{eq:regularity_estimate}. For the second, the identity
\[
k_0(\boldsymbol x,\mathcal P)-k_0(\boldsymbol x,P)
=\int_0^1\nabla_y k_0(\boldsymbol x,\boldsymbol y_\theta)\cdot\boldsymbol e\,\mathrm d\theta
\]
and \(\|\nabla_y k_0(\boldsymbol x,\boldsymbol y)\|=1/(4\pi\|\boldsymbol x-\boldsymbol y\|^2)\) give \(Cs^2/q^2\). Since \(s\le q\), this proves \eqref{eq:geometric_bound_single} in the first region.

For the double layer, separate surface measure, normal, and source displacement:
\[
\begin{aligned}
&\partial_n k_0(\boldsymbol x,\mathcal P)\mathcal J-\partial_{n_0}k_0(\boldsymbol x,P)J\\
&\quad=(\mathcal J-J)\partial_n k_0(\boldsymbol x,\mathcal P)
+J(\boldsymbol n-\boldsymbol n_0)\cdot\nabla_y k_0(\boldsymbol x,\mathcal P)\\
&\qquad\quad+J[\partial_{n_0}k_0(\boldsymbol x,\mathcal P)-\partial_{n_0}k_0(\boldsymbol x,P)].
\end{aligned}
\]
The first two terms are bounded by \(Cs/q^2\). Holding \(\boldsymbol n_0\) fixed, the last difference equals
\[
\int_0^1\boldsymbol n_0\cdot D_y^2k_0(\boldsymbol x,\boldsymbol y_\theta)\boldsymbol e\,\mathrm d\theta.
\]
The Hessian bound \(\|D_y^2k_0(\boldsymbol x,\boldsymbol y)\|\le C\|\boldsymbol x-\boldsymbol y\|^{-3}\), together with \eqref{eq:segment_distance}, gives \(Cs^2/q^3\). This proves \eqref{eq:geometric_bound_double} in the first region.

No ordering of the curved and tangent source point distances is required here: the curved element may bend either toward or away from the target. The argument uses only that their separation is \(O(s^2)\), so the reverse triangle inequality transfers the tangent distance lower bound to the entire connecting segment.

\emph{Case 2: \(s>s_*\).}
Taylor's bound no longer guarantees control along the segment. However, due to \eqref{eq:curved_distance_comparison} and \eqref{eq:tangent_distance} both endpoints have a positive distance from the target, since \(q\ge s>s_*\). Estimating the integrands separately gives, for the single layer,
\[
|k_0(\boldsymbol x,\mathcal P)\mathcal J-k_0(\boldsymbol x,P)J|
\le\frac{C}{q}\le\frac{C}{s_*}\frac{s}{q},
\]
and, for the double layer,
\[
|\partial_n k_0(\boldsymbol x,\mathcal P)\mathcal J-\partial_{n_0}k_0(\boldsymbol x,P)J|
\le\frac{C}{q^2}\le\frac{C}{s_*}\frac{s}{q^2}.
\]
Absorbing \(1/s_*\) into the constants proves both estimates on the whole reference element.
\end{proof}

For the double layer, the \(1/q\) bound is generally sharp: in the limit \(\boldsymbol x\to\boldsymbol x_0\) with \(\hat{\boldsymbol y}\ne\hat{\boldsymbol x}_0\) fixed, the tangent kernel tends to zero, while the curved numerator has a quadratic leading term determined by the second fundamental form. In directions of nonzero normal curvature this gives a \(1/s\) remainder~\cite{steinbach2008numerical}.

\subsection{Density approximation}\label{subsec:density_approximation}

Assume that the density \(\varphi\) is \(C^1\) on the curved element. Its pullback on \(\hat T\) is Lipschitz continuous, so subtracting \(\varphi_0 = \varphi( \boldsymbol x_0)\) supplies one factor \(s\).

\paragraph{Single layer potential}
For \(\int_{\mathcal T}k_0(\boldsymbol x,\boldsymbol y)[\varphi(\boldsymbol y)-\varphi_0]\,\mathrm d\sigma_y\), use \(|\varphi(\boldsymbol y)-\varphi_0|\le Cs\) and \(|k_0| = 1/(4\pi r)\) to obtain
\[
|k_0(\boldsymbol x,\boldsymbol y)[\varphi(\boldsymbol y)-\varphi_0]|
\le C\frac{s}{q}\le C.
\]

\paragraph{Double layer potential}
For \(\int_{\mathcal T}\partial_{n_y}k_0(\boldsymbol x,\boldsymbol y)[\varphi(\boldsymbol y)-\varphi_0]\,\mathrm d\sigma_y\), use \(|\varphi(\boldsymbol y)-\varphi_0|\le Cs\) and \(|\partial_{n_y}k_0|\le1/(4\pi r^2)\) to obtain
\[
|\partial_{n_y}k_0(\boldsymbol x,\boldsymbol y)[\varphi(\boldsymbol y)-\varphi_0]|
\le C\frac{s}{q^2}\le\frac{C}{q}.
\]
The same bounds hold after pullback, since \(\mathcal J\) is bounded.

Thus the geometric and density remainders are bounded for the single layer and at most single layer singular for the double layer, with constants independent of \(\delta\). This reduction motivates the Duffy rule of Section~\ref{sec:singularity_extraction}, whose Jacobian contributes a factor proportional to \(s\). It does not imply uniform smoothness: derivatives may grow as \(\delta\to0\). No fixed order quadrature error estimate uniform in \(\delta\) is claimed; Section~\ref{sec:numerical_experiments} examines the quadrature behavior numerically.

\section{Numerical Experiments}\label{sec:numerical_experiments}

We first perform two complementary Helmholtz experiments with the same mesh, geometry order, trace spaces, and interpolated Cauchy data. The first experiment tests the complete representation formula against a point source solution. The second experiment tests the double layer potential directly through its jump relation and uses the discrete trace itself as the exact limiting reference. Thus, the first experiment is a global quality measure for superposed single and double layer potentials, whereas the second is a diagnostic for the double layer potential. A third experiment increases the wavenumber and the polynomial orders at a fixed mesh generation parameter to test the method with increasingly oscillatory data.

For each configuration, the discrete surface \(\Gamma_h\) and the discrete densities are fixed during the quadrature comparisons and regarded as the exact input data. No boundary integral equation is solved. Curved elements and nonconstant densities are retained in the evaluation, including the complete geometric and density remainders.

All computations use NGSolve~\cite{schoeberl2014cpp11}. For Experiments 1 and 2, we use a unit sphere centered at the origin, meshed with Netgen~\cite{schoeberl2014cpp11} using the mesh generation parameter \texttt{maxh=0.2}. The discrete surface \(\Gamma_h\) consists of \(722\) triangular elements with geometry of order \(3\).

In Experiments 1 and 2, the densities are constructed from the field
\[
u(\boldsymbol y)
=\frac{\exp(i\kappa\|\boldsymbol y-\boldsymbol x_s\|)}
{\|\boldsymbol y-\boldsymbol x_s\|},
\qquad
\boldsymbol x_s=(0.20,-0.15,0.10),
\qquad \kappa=1.
\]
The densities \(m_h\) and \(j_h\) are obtained from \(u\) and \(-\boldsymbol n_y\cdot\nabla u\), respectively, in the complex continuous trace space of degree \(3\) and discontinuous surface space of degree \(2\). Their construction uses local \(L^2\) projections and averaging at shared degrees of freedom. Experiment 3 rebuilds the geometry and densities for each wavenumber and polynomial order. All potentials are evaluated without fast multipole acceleration.

In Experiments 1 and 2, we compare three integration strategies on the same discrete problem. \textbf{Naive Gauss} applies the Gauss rule of the requested order to the complete integrand on every element. \textbf{Duffy only} uses the nearfield test, the closest point, and the Duffy rule \(Q\) of Section~\ref{sec:singularity_extraction}, but applies \(Q\) to the complete integrand, without the extraction of step~3. \textbf{Analytical + Duffy} is the method of Section~\ref{sec:singularity_extraction}. Both Duffy variants therefore use the same nearfield elements, closest points, and rules \(Q\), and all three methods use the same Gauss rule on far field elements.

All three methods use a requested integration order equal to the density degree plus two plus the quadrature bonus. In Experiments 1 and 2, the bonuses \(5,7,\ldots,21\) therefore give orders \(9,11,\ldots,25\) for the single layer term and \(10,12,\ldots,26\) for the double layer term.

The Gaussian triangle rule uses a collapsed tensor product of Gauss--Jacobi and Gauss--Legendre rules. The Duffy rule uses a product of two Gauss--Legendre rules on each reference subtriangle with common vertex at the closest point~\cite{duffy1982quadrature}. Equal requested orders do not imply equal computational work. Throughout this section the method names are \textbf{naive Gauss}, \textbf{Duffy only}, and \textbf{analytical + Duffy}.

\subsection{Experiment 1: Helmholtz representation formula}

We consider the Helmholtz point source field \(u\) defined above.
Its exact traces on \(\Gamma_h\) are interpolated to obtain the data \(m_h\) and \(j_h\), and the numerical representation is
\[
\begin{aligned}
u_h^M(\boldsymbol x)&=S^M(j_h)(\boldsymbol x)+D^M(m_h)(\boldsymbol x),\\
M&\in\{\text{naive Gauss},\text{Duffy only},\text{analytical + Duffy}\}.
\end{aligned}
\]
The target \(\boldsymbol x_\delta=\boldsymbol v+\delta\,\boldsymbol v/\|\boldsymbol v\|\), \(\delta\in\{10^{-1},10^{-2},\ldots,10^{-6}\}\), approaches a supporting vertex \(\boldsymbol v\) of \(\Gamma_h\) from the exterior along the radial direction. 

\begin{figure}
\centering
\includegraphics[width=0.92\textwidth]{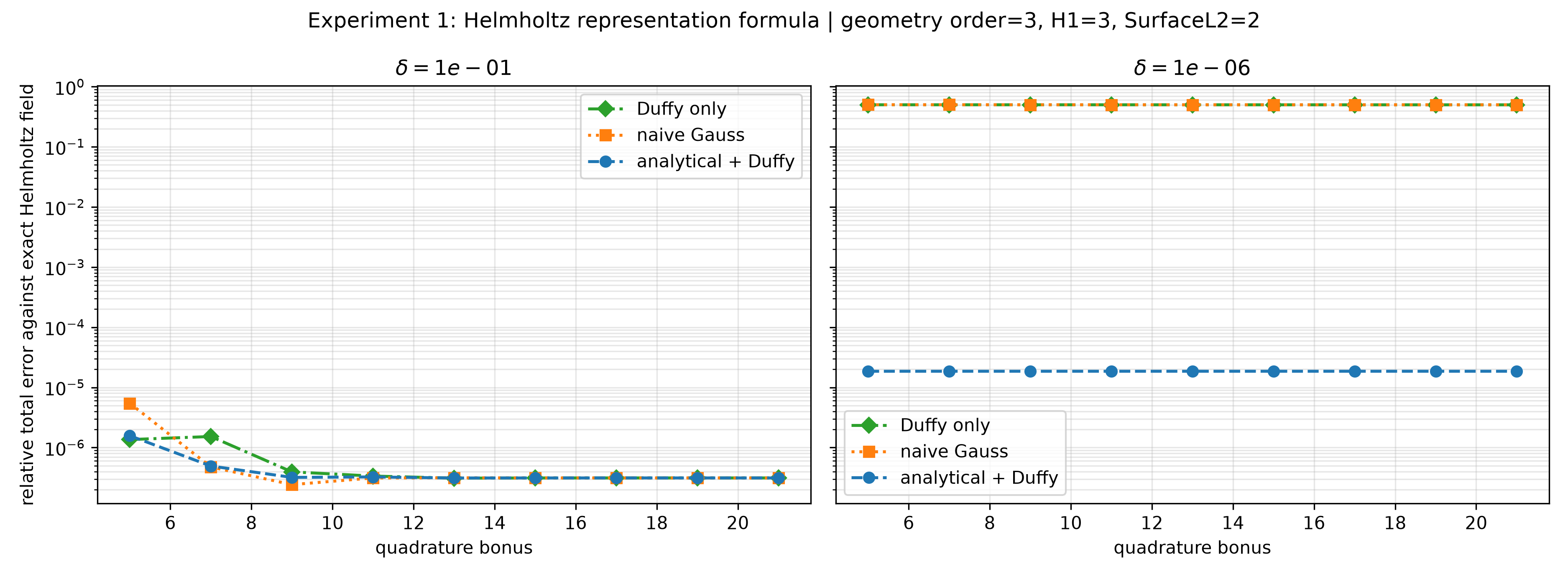}
\caption{Experiment 1: relative total error of the Helmholtz representation formula for \textbf{naive Gauss}, \textbf{Duffy only}, and \textbf{analytical + Duffy}. The two panels show the largest and smallest target distances, against the quadrature bonus. All methods use the same curved geometry and the same interpolated traces.}
\label{fig:helmholtz_representation_comparison}
\end{figure}

For each method, the total relative error against the analytical field is
\[
E_{\mathrm{tot}}^M(\boldsymbol x_\delta)
=\frac{|u(\boldsymbol x_\delta)-u_h^M(\boldsymbol x_\delta)|}{|u(\boldsymbol x_\delta)|}.
\]
Figure~\ref{fig:helmholtz_representation_comparison} shows the relevant qualitative separation: at \(\delta=10^{-6}\), \textbf{naive Gauss} and \textbf{Duffy only} have errors of order one for every bonus, whereas \textbf{analytical + Duffy} stays at a small error level that does not change with the bonus. At \(\delta=10^{-1}\), all three methods agree once the bonus is moderate. The Duffy transformation alone can improve the behavior at intermediate distances, but it does not remove the dominant nearfield difficulty at the smallest distance. Thus, in the present comparison, the decisive step is the analytical extraction.

The total error contains the quadrature error and the propagated interpolation error of the traces \(m_h\) and \(j_h\). The bonus independence of the \textbf{analytical + Duffy} error indicates that the quadrature is not its dominant contribution.

The advantage of this experiment is that it tests the Helmholtz representation against a geometry-independent exact field.
Its limitation is intrinsic to the representation formula: errors in the single and double layer terms can cancel or reinforce.
A small total error therefore does not establish separate accuracy of either potential.

\subsection{Experiment 2: Helmholtz double layer jump}

\begin{figure}
\centering
\begin{tikzpicture}[font=\small,>=Latex,
  point/.style={circle,fill=black,inner sep=1.4pt},
  mesh/.style={black!35,line width=.3pt}]
\definecolor{jumpout}{RGB}{0,158,115}
\definecolor{jumpin}{RGB}{230,159,0}
\draw[mesh]
  (-4.839,-0.488)--(-4.606,-0.322)--(-4.368,-0.162)--(-4.126,-0.009)--(-3.882,0.136)
    --(-3.634,0.275)--(-3.384,0.406)--(-3.132,0.530)--(-2.879,0.645)
  (-2.879,0.645)--(-2.879,0.545)--(-2.877,0.436)--(-2.872,0.320)--(-2.866,0.196)
    --(-2.857,0.064)--(-2.846,-0.075)--(-2.833,-0.221)--(-2.818,-0.374)
  (-4.839,-0.488)--(-4.598,-0.450)--(-4.352,-0.420)--(-4.102,-0.396)--(-3.850,-0.378)
    --(-3.594,-0.367)--(-3.337,-0.363)--(-3.078,-0.365)--(-2.818,-0.374)
  (-2.879,0.645)--(-2.594,0.771)--(-2.304,0.887)--(-2.011,0.994)--(-1.716,1.090)
    --(-1.419,1.175)--(-1.121,1.249)--(-0.823,1.313)--(-0.526,1.365)
  (-0.526,1.365)--(-0.546,1.300)--(-0.565,1.225)--(-0.584,1.140)--(-0.603,1.044)
    --(-0.621,0.939)--(-0.638,0.824)--(-0.655,0.699)--(-0.671,0.566)
  (-2.879,0.645)--(-2.610,0.662)--(-2.338,0.672)--(-2.063,0.674)--(-1.786,0.668)
    --(-1.507,0.655)--(-1.228,0.633)--(-0.949,0.603)--(-0.671,0.566)
  (-0.526,1.365)--(-0.252,1.340)--(0.023,1.305)--(0.299,1.260)--(0.575,1.206)
    --(0.851,1.143)--(1.125,1.070)--(1.398,0.989)--(1.668,0.898)
  (1.668,0.898)--(1.380,0.888)--(1.089,0.868)--(0.796,0.840)--(0.502,0.803)
    --(0.208,0.756)--(-0.086,0.702)--(-0.379,0.638)--(-0.671,0.566)
  (-2.818,-0.374)--(-2.556,-0.229)--(-2.292,-0.092)--(-2.025,0.038)--(-1.755,0.160)
    --(-1.485,0.275)--(-1.213,0.380)--(-0.942,0.478)--(-0.671,0.566)
  (-2.818,-0.374)--(-2.563,-0.395)--(-2.306,-0.422)--(-2.046,-0.457)--(-1.784,-0.497)
    --(-1.522,-0.544)--(-1.258,-0.597)--(-0.995,-0.657)--(-0.732,-0.722)
  (-2.771,-1.930)--(-2.523,-1.757)--(-2.271,-1.589)--(-2.018,-1.428)--(-1.762,-1.273)
    --(-1.505,-1.124)--(-1.247,-0.983)--(-0.989,-0.849)--(-0.732,-0.722)
  (-2.818,-0.374)--(-2.820,-0.542)--(-2.819,-0.719)--(-2.817,-0.904)--(-2.812,-1.096)
    --(-2.805,-1.295)--(-2.796,-1.501)--(-2.784,-1.713)--(-2.771,-1.930)
  (1.668,0.898)--(1.639,0.804)--(1.609,0.701)--(1.578,0.591)--(1.545,0.472)
    --(1.511,0.345)--(1.476,0.211)--(1.440,0.069)--(1.403,-0.079)
  (1.668,0.898)--(1.909,0.809)--(2.150,0.713)--(2.389,0.608)--(2.628,0.497)
    --(2.865,0.379)--(3.099,0.253)--(3.331,0.122)--(3.559,-0.017)
  (3.559,-0.017)--(3.298,0.000)--(3.033,0.010)--(2.765,0.013)--(2.495,0.008)
    --(2.223,-0.003)--(1.950,-0.021)--(1.676,-0.047)--(1.403,-0.079)
  (-0.732,-0.722)--(-0.724,-0.905)--(-0.717,-1.094)--(-0.708,-1.291)--(-0.700,-1.493)
    --(-0.691,-1.702)--(-0.681,-1.916)--(-0.671,-2.135)--(-0.660,-2.358)
  (-2.771,-1.930)--(-2.513,-1.966)--(-2.252,-2.007)--(-1.989,-2.053)--(-1.724,-2.104)
    --(-1.459,-2.161)--(-1.192,-2.222)--(-0.926,-2.288)--(-0.660,-2.358)
  (3.559,-0.017)--(3.530,-0.133)--(3.498,-0.255)--(3.463,-0.385)--(3.427,-0.521)
    --(3.388,-0.663)--(3.347,-0.811)--(3.304,-0.964)--(3.259,-1.123)
  (1.403,-0.079)--(1.638,-0.188)--(1.874,-0.304)--(2.109,-0.426)--(2.342,-0.554)
    --(2.575,-0.688)--(2.805,-0.827)--(3.033,-0.972)--(3.259,-1.123)
  (1.403,-0.079)--(1.395,-0.234)--(1.386,-0.396)--(1.377,-0.565)--(1.366,-0.741)
    --(1.354,-0.924)--(1.342,-1.112)--(1.328,-1.307)--(1.314,-1.506)
  (-0.732,-0.722)--(-0.477,-0.799)--(-0.221,-0.883)--(0.036,-0.972)--(0.293,-1.068)
    --(0.550,-1.169)--(0.806,-1.276)--(1.061,-1.388)--(1.314,-1.506)
  (3.259,-1.123)--(3.022,-1.152)--(2.782,-1.187)--(2.541,-1.227)--(2.297,-1.273)
    --(2.052,-1.323)--(1.807,-1.379)--(1.560,-1.440)--(1.314,-1.506)
  (-0.660,-2.358)--(-0.414,-2.234)--(-0.167,-2.115)--(0.081,-2.000)--(0.329,-1.891)
    --(0.576,-1.786)--(0.824,-1.687)--(1.070,-1.594)--(1.314,-1.506)
  (1.314,-1.506)--(1.331,-1.703)--(1.347,-1.906)--(1.363,-2.115)--(1.377,-2.329)
    --(1.391,-2.547)--(1.404,-2.770)--(1.416,-2.997)--(1.427,-3.228)
  (-0.660,-2.358)--(-0.400,-2.450)--(-0.139,-2.547)--(0.123,-2.649)--(0.385,-2.756)
    --(0.647,-2.867)--(0.909,-2.983)--(1.169,-3.103)--(1.427,-3.228)
  (3.259,-1.123)--(3.258,-1.297)--(3.255,-1.477)--(3.250,-1.663)--(3.243,-1.855)
    --(3.234,-2.051)--(3.223,-2.252)--(3.210,-2.458)--(3.195,-2.667)
  (1.314,-1.506)--(1.552,-1.633)--(1.791,-1.766)--(2.029,-1.904)--(2.266,-2.047)
    --(2.501,-2.196)--(2.735,-2.349)--(2.966,-2.506)--(3.195,-2.667)
  (1.427,-3.228)--(1.651,-3.146)--(1.875,-3.067)--(2.098,-2.991)--(2.320,-2.919)
    --(2.541,-2.851)--(2.761,-2.786)--(2.979,-2.725)--(3.195,-2.667);
\draw[geomcurve,thick]
  (-0.671,0.566)--(-0.413,0.511)--(-0.153,0.449)--(0.107,0.379)--(0.368,0.301)
    --(0.629,0.217)--(0.888,0.125)--(1.146,0.026)--(1.403,-0.079)--(1.139,-0.135)
    --(0.873,-0.197)--(0.606,-0.268)--(0.338,-0.345)--(0.069,-0.429)--(-0.199,-0.520)
    --(-0.466,-0.618)--(-0.732,-0.722)--(-0.726,-0.535)--(-0.720,-0.355)--(-0.713,-0.182)
    --(-0.706,-0.016)--(-0.698,0.142)--(-0.689,0.292)--(-0.680,0.434)--cycle;
\coordinate (y0) at (0,0);
\coordinate (xout) at (0.000,0.800);
\coordinate (xin) at (0.000,-0.800);
\draw[thick,densely dashed] (xin)--(y0);
\draw[thick] (y0)--node[pos=0.75,right] {$\delta\boldsymbol n_h$} (xout);
\node[point,fill=jumpin,label={right:$\boldsymbol x_\delta^{\mathrm{in}}$}] at (xin) {};
\node[point,label={left:$\boldsymbol y_0$}] at (y0) {};
\node[point,fill=jumpout,label={above:$\boldsymbol x_\delta^{\mathrm{out}}$}] at (xout) {};
\end{tikzpicture}
\caption{Experiment 2: symmetric approach points on both sides of the same discrete surface element. The anchor \(\boldsymbol y_0\) lies in the element interior; the target points are placed along its outward normal, drawn at the enlarged offset \(0.08\) for visibility.}
\label{fig:helmholtz_double_layer_jump_approach}
\end{figure}
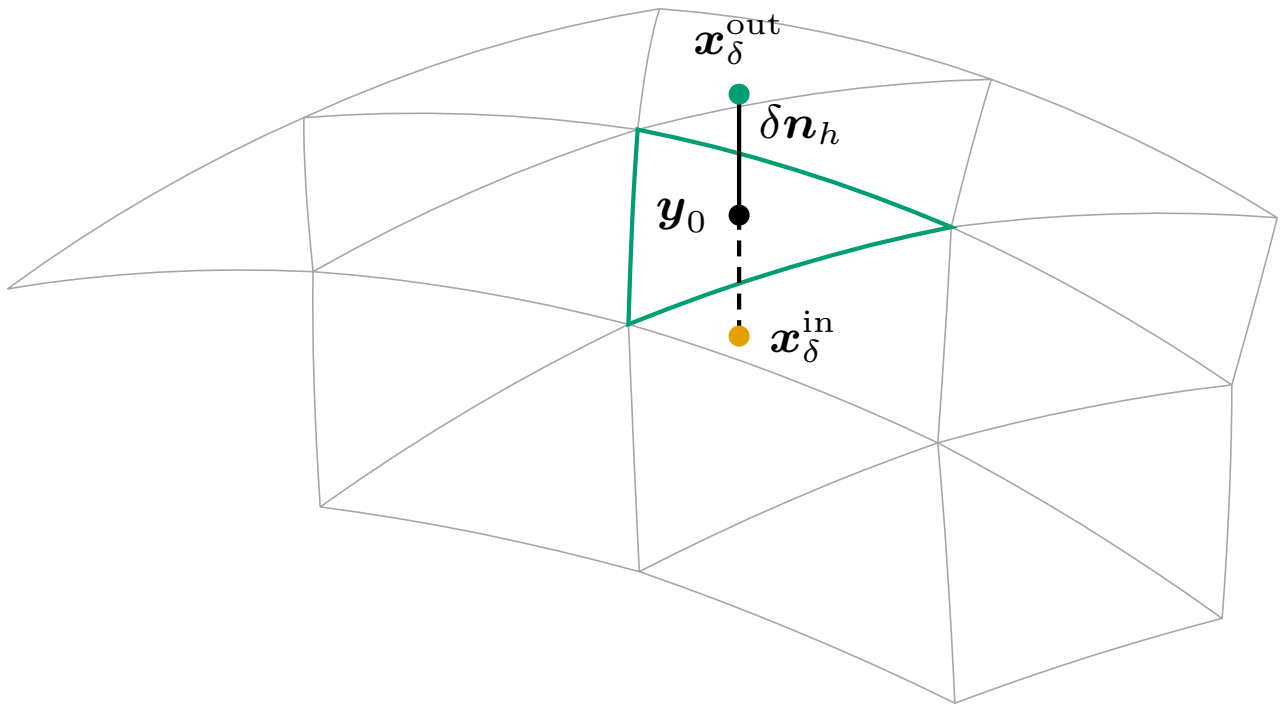

We select an interior point \(\boldsymbol y_0\) of one surface element as the image of the reference triangle barycenter. Let \(\boldsymbol n_h\) be the outward normal of that element at \(\boldsymbol y_0\). Evaluation points are placed symmetrically on both sides,

\[
\boldsymbol x_\delta^{\mathrm{out}}=\boldsymbol y_0+\delta\boldsymbol n_h,
\qquad
\boldsymbol x_\delta^{\mathrm{in}}=\boldsymbol y_0-\delta\boldsymbol n_h,
\]
with \(\delta\in\{10^{-1},10^{-2},\ldots,10^{-6}\}\), as sketched in Figure~\ref{fig:helmholtz_double_layer_jump_approach}.

The Helmholtz double layer potential is discontinuous across the boundary, see Steinbach~\cite{steinbach2008numerical}, more precisely it holds

\[
D(m_h)(\boldsymbol x_\delta^{\mathrm{out}})-D(m_h)(\boldsymbol x_\delta^{\mathrm{in}})
\longrightarrow m_h(\boldsymbol y_0).
\]

The reference value \(m_h(\boldsymbol y_0)\) is taken from the discrete trace. 
For each method, the reported relative jump defect is
\[
E_{\mathrm{jump}}^M(\delta)=
\frac{\left|D^M(m_h)(\boldsymbol x_\delta^{\mathrm{out}})-D^M(m_h)(\boldsymbol x_\delta^{\mathrm{in}})-m_h(\boldsymbol y_0)\right|}
{|m_h(\boldsymbol y_0)|}, \qquad m(\boldsymbol y_0) \not = 0.
\]

\begin{figure}
\centering
\includegraphics[width=0.92\textwidth]{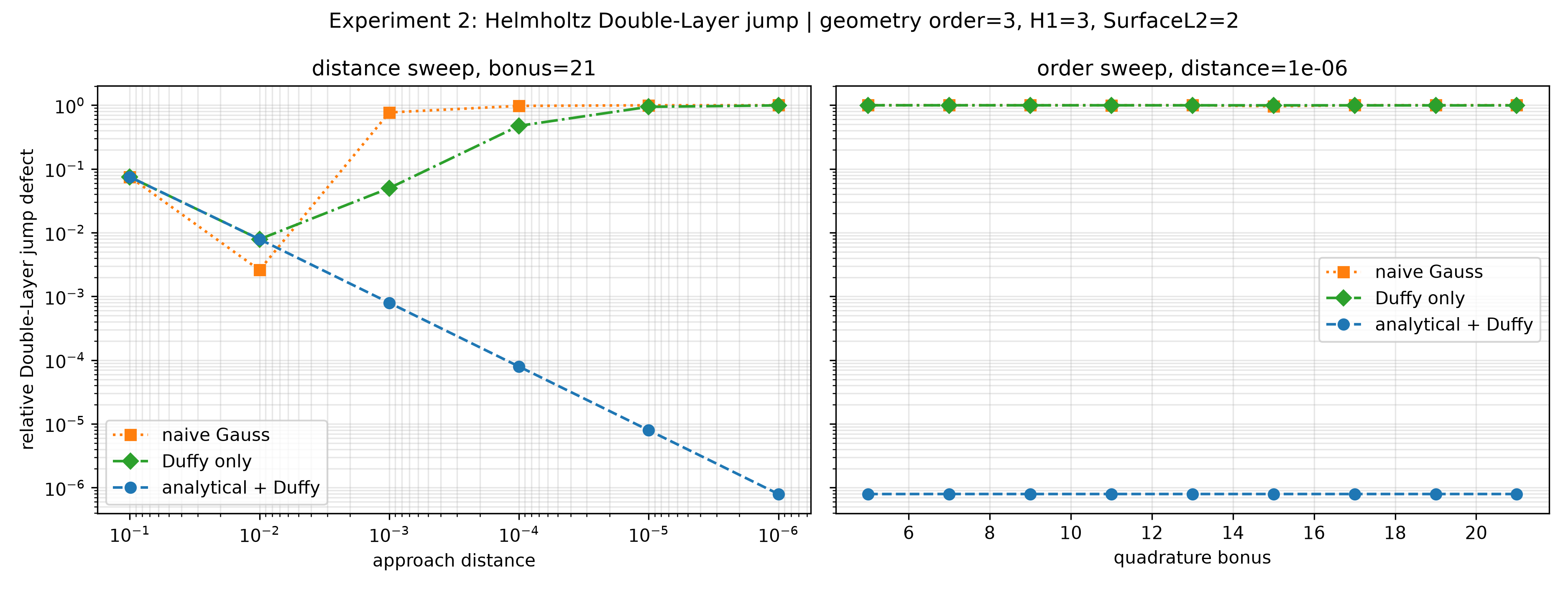}
\caption{Experiment 2: relative Helmholtz double layer jump defects for \textbf{naive Gauss}, \textbf{Duffy only}, and \textbf{analytical + Duffy}. Left: distance sweep at the largest tested quadrature bonus, with the distance decreasing to the right. Right: sweep over the quadrature bonus at \(\delta=10^{-6}\).}
\label{fig:helmholtz_double_layer_jump_defects}
\end{figure}

Figure~\ref{fig:helmholtz_double_layer_jump_defects} shows that, at fixed quadrature bonus, \textbf{naive Gauss} and \textbf{Duffy only} develop large jump defects as the target approaches the surface. \textbf{Analytical + Duffy} instead has a defect that decreases proportionally to \(\delta\), consistent with an approach error of order \(\delta\).

\paragraph{Dependence on quadrature order}

We next fix the smallest approach distance, \(\delta=10^{-6}\), and vary the quadrature bonus. This experiment measures the sensitivity of the jump diagnostics to the numerical integration order.

The double layer jump defects obtained with singularity extraction change little over the tested quadrature orders, while those of \textbf{naive Gauss} and \textbf{Duffy only} remain near one; see the right panel of Figure~\ref{fig:helmholtz_double_layer_jump_defects}. 

Thus, increasing the order provides little improvement in this jump diagnostic for this configuration. The observation does not establish that low order quadrature suffices for other geometries, densities, wavenumbers, and target locations.

This experiment has an advantage over Experiment 1: it targets the double layer contribution directly and its limiting reference is exact for the discrete trace. Experiment 2 contains no trace interpolation error in its limiting reference. It does, however, contain the finite distance approach error and the difference of the two one-sided quadrature errors. Equal one-sided errors may cancel, so the jump defect is a consistency diagnostic, not an estimate of either one-sided value error.

\subsection{Experiment 3: increasing wavenumber with order refinement}\label{subsec:kappa_order_experiment}

Laplace extraction addresses the near singular kernel behavior, while the oscillatory densities and Helmholtz correction still require numerical resolution. We therefore test \textbf{analytical + Duffy} with increasing wavenumber and polynomial order, keeping the mesh generation parameter \(h=\texttt{maxh}=0.2\) and the radial vertex offset \(\delta=10^{-6}\) fixed. The unit sphere, interior point source, and exterior vertex approach are as in Experiment 1. For each configuration the mesh is regenerated with the same \(h\); the mesh size is not refined with the wavenumber. The geometry and continuous trace orders are raised together according to
\[
p=\lceil 3+2\kappa h\rceil,
\qquad
\begin{array}{c|ccccc}
\kappa & 1 & 2 & 5 & 10 & 50\\
\hline
p & 4 & 4 & 5 & 7 & 23
\end{array}
\]
and the discontinuous flux order is \(p-1\). Thus \(\kappa h\) grows from \(0.2\) to \(10\), and polynomial enrichment provides the additional resolution.

For each configuration, we vary the quadrature bonus \(b\in\{8,16,24,32,40\}\), using the same discrete geometry and densities throughout this sweep. The requested integration orders are \(p+1+b\) for the single layer and \(p+2+b\) for the double layer. Hence even a fixed bonus corresponds to increasing quadrature order as \(p\) grows. We report the total relative error against the exact point source field, as in Experiment 1.

\begin{figure}[tbp]
\centering
\includegraphics[width=\textwidth]{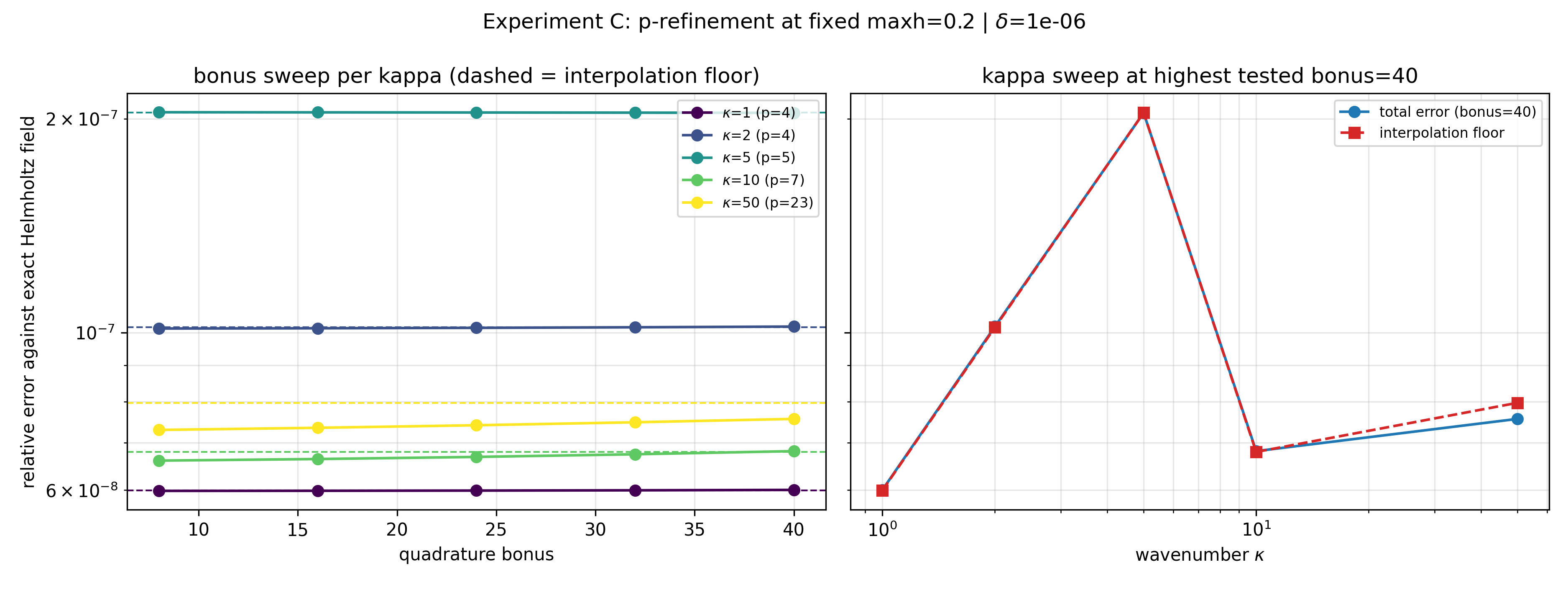}
\caption{Experiment 3: wavenumber sweep with joint geometry and density order refinement at \(\texttt{maxh}=0.2\) and \(\delta=10^{-6}\), using \textbf{analytical + Duffy}. Left: total relative error versus quadrature bonus for the five \((\kappa,p)\) pairs. Right: total error at bonus \(40\) versus \(\kappa\). The dashed curves, labeled ``interpolation floor'' in the legend, represent \(E_{\mathrm{ref}}\) and are not independent interpolation error measurements. } \label{fig:helmholtz_kappa_order_sweep}
\end{figure}

For an additional quadrature comparison, the same method is evaluated at bonus
\[
b_{\mathrm{ref}}=\lfloor30+4\kappa h\rfloor
\in\{30,31,34,38,70\}.
\]
Let \(u_h^{(b)}\) denote the numerical representation at bonus \(b\). The dashed curves in Figure~\ref{fig:helmholtz_kappa_order_sweep} show
\[
E_{\mathrm{ref}(\boldsymbol x_\delta)}=
\frac{|u_h^{(b_{\mathrm{ref}})}(\boldsymbol x_\delta)-u(\boldsymbol x_\delta)|}{|u(\boldsymbol x_\delta)|}, \qquad \delta = 10^{-6}.
\]
It is the representation error at the reference order, not an independently computed interpolation error: it includes any remaining quadrature error, and the reference bonus does not exceed every tested bonus for \(\kappa\le10\).

Figure~\ref{fig:helmholtz_kappa_order_sweep} shows that, with \(h\) fixed and the orders raised with \(\kappa\), the total error of \textbf{analytical + Duffy} stays small for all tested wavenumbers up to \(\kappa=50\). The weak dependence of this error on the tested bonuses indicates that the quadrature is not its dominant contribution.

This experiment extends the nearfield test to oscillatory data without refining the mesh size with the wavenumber. It provides evidence of robustness over the tested range, with geometry, density, and quadrature orders increasing together. It neither isolates the effect of density order alone nor establishes accuracy uniform in the wavenumber at fixed discretization or fixed computational work.

\FloatBarrier
\section{Conclusions}\label{sec:conclusions}

We presented a simple nearfield evaluation scheme for single and double layer potentials on curved high-order boundary elements. The key idea is to subtract the Laplace kernel with constant density on the tangent element at the closest point and to evaluate this contribution analytically, while the remainder is handled by a standard Duffy rule. The construction therefore requires no new quadrature machinery: once Gaussian and Duffy quadrature are available, the implementation only needs the corresponding analytic tangent element formulas. This makes the method convenient for integration into existing BEM codes and postprocessing workflows.

Theoretical estimates show that the remainder integrands are at least one order less singular than the original integrands, with constants independent of the target distance. The bounds cover closest points in the interior, on an edge, and at a vertex. The decomposition is exact before quadrature, so the observed improvement is a direct consequence of the reduced singularity.

The numerical experiments demonstrate the practical effect of this regularization. In the Helmholtz representation formula experiment, \textbf{analytical + Duffy} remains accurate for targets extremely close to the surface, whereas \textbf{naive Gauss} and \textbf{Duffy only} deteriorate to errors of order one. This experiment reflects the intended BEM postprocessing setting. The double layer jump experiment provides a more focused test of the singular potential itself: its limiting reference is free of interpolation error, and the defect of \textbf{analytical + Duffy} decreases with the target distance, while the other two approaches again approach order-one errors. Neither experiment, however, excludes cancellation between the two layer contributions or certifies individual one-sided errors of the representation formula. Finally, the wavenumber study shows that the method remains effective when the wavenumber is increased together with the geometry and density approximation orders, with small representation errors for all tested wavenumbers up to $\kappa=50$.

The same construction applies to Maxwell potentials. They are sums of Helmholtz single layer potentials of the vector density, of the gradient of a Helmholtz single layer potential of its surface divergence, and of the curl of a Helmholtz single layer potential. Their nearfield evaluation uses the same tangent extraction, with the gradient of the planar Laplace single layer formula as additional analytic input. The estimates of Section~\ref{sec:high_order_bem} carry over, since the kernels involved are the single layer kernel and its gradient, which has the same homogeneity as the double layer kernel. 

Edge and vertex projections are covered by the pointwise bounds, while on-surface limiting values and uniform fixed order error estimates are beyond the scope of this study.

The nearfield evaluation can also serve as a building block for high order collocation and postprocessing schemes, since each prescribed target is treated with the same tangent extraction and Duffy rule. A complete high order collocation discretization would additionally require on-surface targets, in particular at edges and vertices, a choice of collocation points, and the assembly of the global operator.

\bibliographystyle{plainnat}
\bibliography{references}

\end{document}